\documentclass[12pt,letterpaper]{amsart}
\usepackage[T1]{fontenc}
\usepackage{lmodern}
\usepackage{amssymb,mathtools}
\usepackage[textwidth=5.85in,textheight=8.6in,centering]{geometry}
\usepackage{microtype}
\usepackage{graphicx,etoolbox}
\usepackage[hidelinks]{hyperref}
\hypersetup{pdfauthor={Caius Folkerts},
  pdftitle={The lower bound theorem for cubical polytopes}}

\makeatletter
\patchcmd{\@setauthors}{\MakeUppercase{\authors}}
  {\scalebox{.95}{\MakeUppercase{\authors}}}
  {}{\PackageWarning{preprint}{Author size unchanged}}
\makeatother

\newtheorem{theorem}{Theorem}[section]
\newtheorem{conjecture}[theorem]{Conjecture}
\numberwithin{equation}{section}
\newtheorem{lemma}[theorem]{Lemma}
\newtheorem{prop}[theorem]{Proposition}
\newtheorem{cor}[theorem]{Corollary}
\newcommand{\R}{\mathbb R}
\newcommand{\F}{\mathbb F}
\newcommand{\Q}{\mathbb Q}
\newcommand{\gc}{g^{\mathrm{c}}}
\newcommand{\hc}{h^{\mathrm{c}}}
\newcommand{\dd}{\Bigl\lvert\,\lvert B\rvert-\lvert W\rvert\,\Bigr\rvert}
\newcommand{\art}[1]{\textit{#1}}

\title{The lower bound theorem for cubical polytopes}
\author{Caius Folkerts}
\address{Caius Folkerts}
\email{caiusdfolkerts@gmail.com}
\date{}

\begin{document}
\begin{abstract}
In 1993 Jockusch conjectured that the face numbers of stacked cubical
polytopes give lower bounds for the number of $i$-faces of a cubical
$d$-polytope $P$ with $n$ vertices. This is known as the Cubical Lower
Bound Conjecture. We prove this conjecture and show that if $d\geq4$
and equality holds for some $1\leq i\leq d-1$, then $P$ is stacked cubical.
The lower bounds hold more generally for closed connected cubical
homology $(d-1)$-manifolds,~$d\geq4$.
\end{abstract}
\maketitle

\section{Introduction}

Among the classical families of convex polytopes are the \emph{cubical} \(d\)-polytopes, whose facets are combinatorially isomorphic to \((d-1)\)-cubes. Of particular interest are \emph{stacked cubical polytopes}, constructed by starting with a \(d\)-cube and successively adjoining further cubes along facets in such a way that the union remains convex at every step. The number of faces of each dimension in a stacked cubical polytope is determined by its number of vertices, and Jockusch~\cite[\S3]{J} conjectured in 1993 that the resulting expressions give lower bounds for the face numbers of every cubical \(d\)-polytope.

In this paper we prove the Cubical Lower Bound Conjecture and characterise the polytopes that attain equality.

The corresponding Lower Bound Theorem for simplicial polytopes was proved by Barnette~\cite{Ba71,Ba}, with bounds given by stacked simplicial polytopes. Although Jockusch's conjecture concerns all face numbers, the lower bound for edges is as strong as the general statement~\cite[\S4, Remark~3]{J}, since the remaining inequalities can be derived by summing Barnette's lower bounds over the simplicial vertex figures of the polytope. For a \(d\)-polytope \(P\) let \(f(P)=(f_0(P),\ldots,f_{d-1}(P))\) denote its \(f\)-vector, where \(f_i(P)\) is the number of its \(i\)-dimensional faces. We will prove the following theorem.

\begin{theorem}\label{main}
Every cubical $d$-polytope $P$, $d\ge3$, satisfies
\begin{equation}\label{edge}
f_1(P)\ge\frac{d+1}{2}f_0(P)-2^{d-1}.
\end{equation}
For $d\ge4$, equality holds if and only if $P$ is stacked cubical.
\end{theorem}

In fact, we shall show that for \(d\geq4\) equality in \emph{any one} of the conjectured lower bounds characterises the stacked cubical polytopes (Theorem~\ref{faces}).

For \(d=3\), equality in \eqref{edge} follows from Euler's formula. Klee~\cite[Theorem~3.6]{K} proved Jockusch's conjecture for \(d=5\), and more generally the inequality \eqref{edge} for all cubical \(4\)-spheres.

The face numbers of polyhedra have been studied since antiquity (see, e.g., Pappus' enumeration of the Archimedean solids~\cite[Book~V, pp.~\mbox{352--359}]{Pappus}). Besides the trivial cases, the problem of characterising the \(f\)-vectors of \(d\)-polytopes has been solved only for \(d=3\)~\cite{St} and is one of the fundamental problems in the modern combinatorial theory of polytopes. For simplicial polytopes, Barnette's Lower Bound Theorem was an early step towards a complete characterisation of their \(f\)-vectors, which was ultimately given by the celebrated \(g\)-theorem conjectured by McMullen~\cite{M} and proved by Stanley~\cite{S} and by Billera and Lee~\cite{BL}. The numerical conditions of the \(g\)-theorem are conveniently expressed in terms of the \(g\)-vector.

Much less is understood about the \(f\)-vectors of cubical polytopes. On the upper bound side, Joswig and Ziegler~\cite[Theorem~16 and Corollary~19]{JZ} were able to construct neighbourly cubical polytopes, showing in particular that the ratio of facets to vertices is unbounded for every fixed \(d\geq4\). It remains an open question whether these polytopes maximise all face numbers for a given dimension and number of vertices, as conjectured by Kalai~\cite[Conjecture 4.2]{BBC}.

The lower bound problem that we study in this paper is closely related to a question of Adin~\cite{A}, who in 1996 introduced an analogue of the \(g\)-vector for cubical polytopes. One of the consequences of the simplicial \(g\)-theorem is that the \(g\)-vector of a simplicial \(d\)-polytope lies in the nonnegative orthant of \(\mathbb R^{\lfloor d/2\rfloor}\). Adin~\cite[Question 2]{A} asked whether the same is true for cubical polytopes, and the \emph{Cubical Generalised Lower Bound Conjecture} of Babson, Billera and Chan states further that every homogeneous linear inequality satisfied by cubical \(g\)-vectors follows from the inequalities \(g_i^{\mathrm c}\geq0\).

\begin{conjecture}[Babson, Billera and Chan~{\cite[Conjecture~5.2]{BBC}}]\label{bbcintro}
The closed convex cone generated by the cubical $g$-vectors of
$d$-polytopes is the nonnegative orthant in $\R^{\lfloor d/2\rfloor}$.
\end{conjecture}

Adin, Kalmanovich and Nevo~\cite{AKN} proved that this cone contains the nonnegative orthant. Thus, to resolve Conjecture~\ref{bbcintro} it remains only to answer Adin's question.

For \(i=1\), the inequality \(g_1^{\mathrm c}=f_0-2^d\geq0\) was proved by Blind and Blind~\cite{BB90}. For \(d\geq4\), the second entry of the cubical \(g\)-vector is given by
\[
g_2^{\mathrm c}(P)=2f_1(P)-(d+1)f_0(P)+2^d.
\]
Thus our inequality \eqref{edge} is equivalent to \(g_2^{\mathrm c}\geq0\) and affirmatively answers Adin's question for \(i=2\) in all dimensions. As a further application of Theorem~\ref{main}, we prove the Cubical Generalised Lower Bound Conjecture in dimension seven (Corollary~\ref{cone}).

An interesting connection between face numbers of polytopes and the rigidity theory of frameworks was developed by Kalai~\cite[\S4]{Ka}, who used it to give an alternative proof of Barnette's Lower Bound Theorem. By a theorem of Dehn~\cite{Dehn} and Whiteley~\cite{Wh}, the graph of every simplicial \(d\)-polytope, \(d\geq3\), is infinitesimally rigid in \(\mathbb R^d\). A necessary condition for such rigidity is that \(f_1\geq df_0-\binom{d+1}{2}\), which is the Lower Bound Theorem for edges. In the case of cubical polytopes this argument fails already for the \(d\)-cube, since its graph does not have enough edges to be rigid in \(\mathbb R^d\).

On the other hand, a useful property of cubical \(d\)-polytopes is that their graphs are bipartite for \(d\geq3\)~\cite[\S3]{BB}. In 2016, Kalai, Nevo and Novik~\cite[\S\S3, 6.1]{KNN} introduced a notion of rigidity for bipartite graphs and suggested an approach to the Cubical Lower Bound Conjecture along these lines. As in the classical theory, each edge imposes one linear condition on the space of motions. In particular, they observed that one could prove inequality \eqref{edge} by adjoining some number of edges to the graph of a cubical polytope so as to make it rigid in this sense. They showed that such a choice exists for the class of stacked cubical polytopes~\cite[Propositions~6.5 and~6.7]{KNN}.

Inspired by this approach, we study bipartite motions directly on the graph of a cubical polytope. Our proof of \eqref{edge} is based on the observation that for generic parameters a bipartite motion is determined by the motion of any facet. We prove this fact using the infinitesimal rigidity of the simplicial vertex figures.

\patchcmd{\section}{.7\linespacing}{1.15\linespacing}
  {}{\PackageWarning{preprint}{Section spacing unchanged}}
\section{Preliminaries}\label{prelim}

Let $P$ be a cubical $d$-polytope with vertex set $V(P)$
and boundary complex $\partial P$, and let $C$ be a $d$-cube
meeting $P$ in a common facet $F$. We say
that $P\cup C$ is obtained from $P$ by \emph{stacking} $C$ on $F$
if $P\cup C$ is convex and all facets of $P$ and $C$ other than
$F$ remain facets of $P\cup C$.

For a vertex $v$ of $P$ let $L_v$ be the vertex figure of $P$ at $v$.
Since the vertex figure of a cube is a simplex, $L_v$ is a simplicial
$(d-1)$-polytope whose boundary complex is the link of $v$ in $\partial P$.
The vertices of $L_v$ correspond naturally to the neighbours of $v$ in
the graph of $P$, and its edges to the squares of $P$ containing $v$.

More generally, $f_{i-1}(L_v)$ is the number of $i$-faces of $P$
containing $v$. Since each such face has $2^i$ vertices, we have
\begin{equation}\label{incidence}
 \sum_{v\in V(P)} f_{i-1}(L_v)=2^i f_i(P)\qquad(0\le i<d),
\end{equation}
where we follow the usual convention that $f_{-1}=1$.

All cubical complexes considered in this paper are finite, and the
intersection of any two closed cells is either empty or a face of
both. As Babson and Chan observed~\cite[Proposition~2.1]{BC},
the graph of a cubical complex $X$ is bipartite whenever
$H_1(X;\F_2)=0$, since every cycle is then a sum of boundaries of
squares over $\F_2$ and hence has even length. In particular, this
is the case for $X=\partial P$ when $d\geq3$.

We will use ordinary rigidity for the graphs of the vertex figures
of $P$ and bipartite rigidity for the graph of $P$ itself.

Let $G=(V,E)$ be a graph and let $q=(q_a)_{a\in V}$ be a placement
of its vertices in $\R^k$. An \emph{infinitesimal motion} of the
framework $(G,q)$ is an assignment of vectors $v_a\in\R^k$ to the
vertices of $G$ that satisfies the rigidity equations
\begin{equation}\label{bar}
 (q_a-q_b)\cdot(v_a-v_b)=0\qquad(ab\in E).
\end{equation}
For any $t\in\R^k$ and any skew-symmetric $k\times k$ matrix $A$,
the vectors $v_a=t+Aq_a$ satisfy~\eqref{bar}. Such infinitesimal
motions are called \emph{trivial}. The framework $(G,q)$ is said to
be \emph{infinitesimally rigid} if all its infinitesimal motions are trivial.

\begin{theorem}[Dehn and Whiteley~{\cite[Theorems~3.1 and~8.6]{Wh}}]\label{dehn}
Let $G$ be the graph of a simplicial $k$-polytope $L\subset\R^k$,
$k\ge3$, and let $q$ be the placement given by the vertices of $L$.
Then $(G,q)$ is infinitesimally rigid.
\end{theorem}

We will use this theorem in the following form. Any infinitesimal
motion of $L$ which fixes the vertices of a facet is identically zero.
To see this, suppose that $t+Aq_a=0$ at the $k$ vertices of a facet.
The differences of these vertices span a $(k-1)$-dimensional subspace
of $\ker A$, and since a skew-symmetric matrix has even rank, $A=0$
and hence $t=0$.

We turn now to the notion of $(k,l)$-rigidity of bipartite graphs
introduced by Kalai, Nevo and Novik~\cite{KNN}. We are concerned
here only with the case of $(1,d)$-rigidity.

Let $G=(B\sqcup W,E)$ be a bipartite graph. We call the vertices in
$B$ black and those in $W$ white. Associate with each white vertex
$w$ a vector $p_w\in\R^d$. By a \emph{motion} of $G$ we mean an
assignment of vectors $u_b\in\R^d$ to the black vertices and scalars
$s_w\in\R$ to the white vertices that satisfies the rigidity equations
\begin{equation}\label{motion}
 p_w\cdot u_b+s_w=0\qquad(bw\in E).
\end{equation}
The space of all such motions is denoted by $M(G,p)$.

We have taken a small liberty with the definition of Kalai, Nevo and
Novik~\cite[Definition~3.2]{KNN}, who also associate a generic scalar
$t_b$ with each black vertex $b$. In their notation the kernel of the
$(1,d)$-rigidity matrix is given by the equations
\[
 p_w\cdot x_b+t_bs_w=0\qquad(bw\in E).
\]
Dividing through by $t_b$, we recover~\eqref{motion} with $u_b=x_b/t_b$.

For any $u\in\R^d$, there is a motion given by $u_b=u$ for all $b\in B$
and $s_w=-p_w\cdot u$ for all $w\in W$. Such motions are called
\emph{trivial} and form a $d$-dimensional subspace of $M(G,p)$.
If $|W|\geq d$, then $G$ is \emph{$(1,d)$-rigid} if and only if for
generic $p$ all its motions are trivial~\cite[Proposition~3.3]{KNN}.

As usual, by a generic choice of the vectors $p_w$ we mean that their
coordinates are algebraically independent over $\Q$. In particular,
to show that the matrix of~\eqref{motion} has rank at least $r$ for
generic $p$, it suffices to find one choice of the $p_w$ for which
this is the case.

\section{The edge bound}

Throughout this section $P$ is a cubical $d$-polytope, $d\geq4$,
with colour classes $B$ and $W$. By a motion of $P$ or of one of
its faces we mean a motion of the corresponding graph in the sense
of~\eqref{motion}.

We will show that for generic $p$ a motion of $P$ is determined by
the motion of any facet. We first prove a local version of this
assertion concerning the neighbours of a white vertex.

\begin{lemma}\label{local}
Let $F$ be a facet of $P$ and $w$ a white vertex of $F$. For generic
$p$, if a motion of $P$ vanishes at the neighbours of $w$ in $F$,
then it vanishes at all the neighbours of $w$ in $P$. For $d=4$,
it suffices to assume that the motion vanishes at any three neighbours
of $w$.
\end{lemma}

\begin{proof}
Let $(u,s)$ be a motion of $P$ as in the lemma. Identifying the
neighbours of $w$ with the vertices of $L_w$, we see that the
neighbours of $w$ in $F$ form a facet $T$ of $L_w$.

Let us see what restrictions~\eqref{motion} imposes on the vectors
$u_b$ at the vertices of $L_w$. Since $u_b=0$ for $b\in T$, it
follows that $s_w=0$ and hence $p_w\cdot u_b=0$ for all
$b\in V(L_w)$. For each edge $ab$ of $L_w$, let $z_{ab}$ be the
vertex opposite $w$ in the corresponding square of $P$. Applying
\eqref{motion} to the edges $az_{ab}$ and $bz_{ab}$, we obtain
\[
 p_{z_{ab}}\cdot u_a=-s_{z_{ab}}=p_{z_{ab}}\cdot u_b.
\]
Thus the $u_b$ satisfy
\begin{equation}\label{pinned}
 \begin{aligned}
 p_w\cdot u_b&=0 &&(b\in V(L_w)),\\
 p_{z_{ab}}\cdot(u_a-u_b)&=0 &&(ab\in E(L_w)),\\
 u_b&=0 &&(b\in T).
 \end{aligned}
\end{equation}

By genericity, it is sufficient to find one choice of $p$ for
which~\eqref{pinned} has only the zero solution.

It is useful here that the vertices $z_{ab}$ are all distinct,
since a square of $P$ is determined by any pair of opposite vertices.
We are thus free to choose the vectors $p_{z_{ab}}$ independently
for the various edges of $L_w$.

Let $q_b\in\R^{d-1}$, $b\in V(L_w)$, be the vertices of a realisation
of $L_w$ and put
\begin{equation}\label{spec}
 p_w=e_d,\qquad p_{z_{ab}}=(q_a-q_b,0).
\end{equation}
Here the ends of each edge may be taken in either order.

With this choice of $p$, the last coordinate of each $u_b$ is zero,
and on dropping this coordinate we obtain
\[
 (q_a-q_b)\cdot(u_a-u_b)=0\qquad (ab\in E(L_w)).
\]
Thus the $u_b$ define an infinitesimal motion of $L_w$ fixing the
vertices of $T$, which is identically zero by Theorem~\ref{dehn}.

(There is of course no reason why the specialisations~\eqref{spec}
for different vertices $w$ should agree.)

For $d=4$ the same argument applies to any three vertices of $L_w$,
since no three of them are collinear.
\end{proof}

\begin{prop}\label{restrict}
Let $F$ be a facet of $P$. For generic $p$, every motion of $P$ is
uniquely determined by its restriction to $F$. Moreover,
\[
 \dim M(F,p)=2^{d-1}.
\]
\end{prop}

\begin{proof}
Suppose that a motion $(u,s)$ of $P$ vanishes on $F$. Since any two
facets of $P$ can be joined by a sequence of adjacent facets, it
suffices to show that the motion vanishes on any facet $F'$ adjacent
to $F$.

Let $R=F\cap F'$. As $F'$ is a cube, every black vertex $b$ of $F'$
outside $R$ has a (unique) white neighbour $w$ in $R$. The motion
vanishes at all the neighbours of $w$ in $F$, and hence by
Lemma~\ref{local} we have $u_b=0$. Thus the motion vanishes at all
the black vertices of $F'$ and by~\eqref{motion} at the white vertices
as well.

To compute the dimension of $M(F,p)$, let us assign arbitrary values
to the scalars $s_w$ at the white vertices of $F$. For each black
vertex $b$ of $F$, we get from~\eqref{motion} $d-1$ linear equations
in the $d$ coordinates of $u_b$. Since the $p_w$ are generic, these
equations are linearly independent. We thus have one free parameter
for each vertex of $F$, and hence
\[
 \dim M(F,p)=|W\cap V(F)|+|B\cap V(F)|=2^{d-1}.\qedhere
\]
\end{proof}

\begin{proof}[Proof of the inequality in Theorem~\ref{main}]
For $d=3$ we have $2f_1=4f_2$, and Euler's formula gives $f_1=2f_0-4$.

Suppose now that $d\geq4$. Since the system~\eqref{motion} consists of
$f_1(P)$ equations in $d|B|+|W|$ unknowns, it follows from
Proposition~\ref{restrict} that
\begin{equation}\label{count}
 d|B|+|W|-f_1(P)\leq\dim M(P,p)\leq2^{d-1}.
\end{equation}
The same inequality holds of course with the roles of $B$ and $W$
interchanged. Averaging the two lower bounds for $f_1(P)$ gives~\eqref{edge}.

The $d$-cube satisfies~\eqref{edge} with equality. Since each stacking
adds $2^{d-1}$ vertices and $(d+1)2^{d-2}$ edges, the same is true
of every stacked cubical polytope.
\end{proof}

In fact, when the two colour classes are of different sizes, it is
possible to get the following slightly stronger bound.

\begin{cor}\label{refinement}
Let $P$ be a cubical $d$-polytope, $d\ge4$, with colour classes
$B$ and $W$. Then, writing $\Delta(P)=\dd$, we have
\begin{equation}\label{strong}
 f_1(P)\ge\frac{d+1}{2}f_0(P)-2^{d-1}+\frac{d-1}{2}\Delta(P).
\end{equation}
\end{cor}
\begin{proof}
Take $|B|\geq |W|$ in~\eqref{count} and observe that
\[
 d|B|+|W|=\frac{d+1}{2}f_0(P)+\frac{d-1}{2}\Delta(P).\qedhere
\]
\end{proof}

For even $d\geq4$, Blind and Blind~\cite[Corollary~1]{BB} proved
that the two colour classes of a cubical $d$-polytope have the same size.
This result was extended by Babson and Chan~\cite[Theorem~2.2]{BC}
to cubical $(d-1)$-spheres. It is perhaps worth mentioning that for
odd $d$ even the entire $f$-vector of $P$ need not determine $\Delta(P)$.

To see this, consider the $4$- and $5$-elementary cubical $5$-polytopes
$P_4$ and $P_5$ of Blind and Blind~\cite[p.~322]{BB95}. Both polytopes
have the $f$-vector $(62,180,210,120,30)$. To describe $P_k$, fix a
vertex of a $6$-cube and let $B_k$ be the union of any $k+1$ of the
six facets containing this vertex. Then $\partial P_k$ is combinatorially
isomorphic to $\partial B_k$.

In either case all but two of the vertices of the $6$-cube are vertices
of $P_k$. Note that the $6$-cube has $32$ vertices of each colour.
In the case of $P_4$ the two missing vertices are adjacent, so that
$P_4$ has $31$ vertices of each colour. However, in the case of $P_5$,
the two missing vertices are opposite and hence of the same colour.
Thus the colour classes of $P_5$ have sizes $30$ and $32$. Since
$\Delta(P_4)=0$ and $\Delta(P_5)=2$, the lower bounds given
by~\eqref{strong} are $170$ and $174$, respectively.

\section{The case of equality}\label{equality}

Let us examine more closely the proof of~\eqref{edge}. As in
Section~3, $P$ is a cubical $d$-polytope, $d\geq4$, and $p$ is
generic. By Proposition~\ref{restrict} a motion of a facet $F$ of
$P$ has at most one extension to a motion of $P$. If equality holds
in~\eqref{edge}, every motion of $F$ has such an extension.

To see this, recall that we obtained~\eqref{edge} by averaging the
two lower bounds for $f_1(P)$ given by~\eqref{count}. Thus equality
in~\eqref{edge} implies equality throughout
\[
 d|B|+|W|-f_1(P)\leq\dim M(P,p)\leq 2^{d-1}
\]
for either choice of the colours. In particular,
$\dim M(P,p)=2^{d-1}=\dim M(F,p)$, which proves the assertion.
Equality on the left says that the equations~\eqref{motion} are
linearly independent.

For the time being we assume only that equality holds throughout
\eqref{count} for one choice of the colours. (We will need this
slightly greater generality in the proof of Corollary~\ref{refeq}.)

Let $S$ be a set of black vertices and let $N(S)$ be the set of
their neighbours. Denote by $U(S)$ the space of restrictions to $S$
of motions of $P$. If $z\in N(S)$ has $r$ neighbours in $S$,
we get $r-1$ linear conditions on the vectors at these vertices by
eliminating $s_z$ from the corresponding $r$ equations in~\eqref{motion}.
Since the original equations are linearly independent, so are the
conditions obtained in this way as $z$ ranges over $N(S)$. Thus
\begin{equation}\label{projection}
 \dim U(S)\leq d|S|-\sum_{z\in N(S)}\bigl(|N(z)\cap S|-1\bigr).
\end{equation}

As in the simplicial case~\cite[Lemma~7.2]{Ka}, we first show that
equality in the lower bound for edges passes to the vertex figures.
For a simplicial $(d-1)$-polytope $L$ we write
\[
 g_2(L)=f_1(L)-(d-1)f_0(L)+\binom d2.
\]

\begin{lemma}\label{figure}
Suppose that equality holds throughout~\eqref{count}. Then for every
white vertex $w$ of $P$,
\[
 g_2(L_w)=0\qquad\text{and}\qquad \dim U(N(w))=1+\binom d2.
\]
Moreover, every four-cycle in the graph of $P$ bounds a square of
$P$, and any two distinct vertices have at most two common neighbours.
\end{lemma}

\begin{proof}
Let $A=N(w)$ and let $T$ consist of the $d-1$ neighbours of $w$ in
a facet $F$ containing $w$. By Lemma~\ref{local} the vectors at the
vertices of $T$ determine those at all the vertices of $A$. Thus
$\dim U(A)=\dim U(T)$, and since every motion of $F$ extends to $P$,
we can compute the latter dimension in $F$.

In $F$ the neighbours of the vertices of $T$ are $w$ itself and
the $\binom{d-1}{2}$ vertices opposite $w$ in the squares through $w$. As in the proof of Proposition~\ref{restrict},
the scalars at these vertices can be chosen arbitrarily, and for
each such choice we have one free parameter at each vertex of $T$.
Conversely, the vectors at the vertices of $T$ determine all these
scalars by~\eqref{motion}. Hence
\[
 \dim U(A)=1+\binom{d-1}{2}+(d-1)=1+\binom d2.
\]

Let us apply~\eqref{projection} to $A$. Writing $m=|A|$, we see that
$w$ contributes $m-1$ to the sum. Also, for each edge $ab$ of $L_w$,
the vertex $z_{ab}$ opposite $w$ in the corresponding square of $P$
contributes at least one. Since the $z_{ab}$ are all distinct, we have
\[
 1+\binom d2\leq dm-(m-1)-f_1(L_w)=1+\binom d2-g_2(L_w).
\]
On the other hand, $g_2(L_w)\geq0$ by the simplicial lower bound
theorem~\cite{Ba}. Thus $g_2(L_w)=0$ and we have equality throughout.

We have also accounted for all the nonzero terms in the sum
in~\eqref{projection}. Apart from $w$, the only vertices with more
than one neighbour in $A$ are the $z_{ab}$, and the only neighbours
of $z_{ab}$ in $A$ are $a$ and $b$. Thus every four-cycle through
$w$ bounds a square. Since $w$ was an arbitrary white vertex, this
is true of every four-cycle in $P$. Two vertices with three common neighbours would then be
opposite vertices of two distinct squares of $P$, which is impossible.
\end{proof}

If we stack a cube on a facet $F$, all the proper faces of $F$
remain faces of the resulting polytope, but $F$ itself does not.
A subcomplex of $\partial P$ is called a \emph{missing facet} of
$P$ if it is combinatorially isomorphic to the boundary of a
$(d-1)$-cube but is not the boundary of a facet of $P$.

Suppose now that equality holds in~\eqref{edge}. Our main task is to
show that unless $P$ is itself a cube, it has a missing facet.
Applying Lemma~\ref{figure} with both choices of the colours, we see
that $g_2(L_v)=0$ for every vertex $v$ of $P$. For $d\geq5$ it
follows from Kalai's theorem~\cite[Theorem~7.1]{Ka} that all the
vertex figures of $P$ are stacked simplicial polytopes.

In dimension four we are less fortunate, since $g_2(L_v)=0$ is
then just Euler's formula. In this case we apply~\eqref{projection}
once more, this time to the neighbours of the neighbours of $v$.

\begin{lemma}\label{four}
Let $P$ be a cubical $4$-polytope attaining equality in~\eqref{edge}.
Each vertex $w$ of $P$ belongs to at least $\deg(w)-4$ missing facets.
\end{lemma}

\begin{proof}
Let $w$ be white and put $A=N(w)$ and $m=|A|$. Since $L_w$ is a
simplicial $3$-polytope on $m$ vertices, there are $3m-6$ squares
and $2m-4$ facets of $P$ containing $w$. Thus it suffices to find
$3m-8$ boundaries of $3$-cubes through $w$. We will count them
according to the vertex opposite $w$.

Let $X=N(A)$, so that $X$ consists of $w$ and the vertices at
distance two from $w$. For each vertex $q$ at distance three from
$w$, let $r_q$ be the number of neighbours of $q$ in $X$ and
$k_q$ the number of squares in which $q$ is opposite a vertex of $A$.

We claim that $k_q\leq r_q$ and that in the case of equality $w$ and
$q$ are opposite vertices of a cube boundary in $\partial P$.

Each of the $k_q$ squares contains two of the $r_q$ edges $qx$,
$x\in X$. How many of these squares can contain a given edge $qx$?
The vertex opposite $q$ must be a common neighbour of $x$ and $w$,
and it determines the square. By Lemma~\ref{figure} there are at most
two such neighbours. Thus $2k_q\leq 2r_q$, with equality only if
each of the $r_q$ edges belongs to two of the squares.

Suppose then that $k_q=r_q$. Since $r_q\geq1$ and two edges at $q$
can determine at most one square, $r_q\geq3$.

Suppose that $r_q\geq4$. By~\eqref{count} and Lemma~\ref{figure},
the space of motions
of $P$ has dimension eight, while its restriction to $A$ has dimension
seven. Thus there is a nonzero motion $(u,s)$ of $P$ which vanishes
on $A$. Then $s_x=0$ for every $x\in X$, so that $u_q$ is orthogonal
to the vectors $p_x$ at the neighbours of $q$ in $X$. Since any four
of these vectors span $\R^4$, it follows that $u_q=0$.

Take any neighbour $x$ of $q$ in $X$ and
let $a,b$ be its two neighbours in $A$. Our motion vanishes at
three neighbours $a,b,q$ of $x$ and hence, by Lemma~\ref{local},
at every neighbour of $x$. But $w,a,x,b$ is a square of $P$ by Lemma~\ref{figure}.
In any facet containing this square, three of the four black
vertices are neighbours of $w$ and the fourth is a neighbour of $x$.
The motion therefore vanishes on the whole facet, which contradicts
Proposition~\ref{restrict}.

Thus we have proved that $r_q=k_q=3$. Let $a,b,c$ be the vertices
opposite $q$ in the three squares. Any two of the squares have an
edge in common. In the case of the first two, the other end of this
edge is adjacent to both $a$ and $b$ and is therefore $z_{ab}$, in
the notation of Lemma~\ref{figure}. Thus the three neighbours of
$q$ in $X$ are $z_{ab},z_{bc},z_{ca}$. The three squares at $q$
together with the three corresponding squares at $w$ form the
boundary of a $3$-cube. This proves the claim.

It remains to count the vertices $q$ for which $k_q=r_q$. To this
end we compare $\sum_q k_q$ with $\sum_q(r_q-1)$, since $k_q-(r_q-1)$
is one in the case of equality and is nonpositive otherwise.

Write $s=|X|$. In summing the degrees of the vertices of $A$ we
count $w$ exactly $m$ times, the $3m-6$ vertices opposite $w$ in a
square twice each, and every other vertex of $X$ just once, by
Lemma~\ref{figure}. Thus
\[
 \sum_{a\in A}\deg(a)=s+(m-1)+(3m-6)=s+4m-7.
\]
There are $3\deg(a)-6$ squares through $a$, one for each edge of
$L_a$. If the vertex opposite $a$ in such a square also belongs to
$A$, the square must contain $w$, since its opposite vertices have
at most two common neighbours. Otherwise the vertex opposite $a$
is at distance three from $w$. Hence
\[
 \sum_q k_q=\sum_{a\in A}(3\deg(a)-6)-2(3m-6)=3s-9,
\]
where we have subtracted twice the number of squares through $w$.

To estimate the second sum we apply~\eqref{projection} to $X$,
this time assigning vectors to the white vertices and scalars to
the black ones. Note that $X$ contains all four white vertices of
any facet through $w$. Their vectors determine the motion of the
facet and hence, by Proposition~\ref{restrict}, the motion of $P$.
Thus $\dim U(X)=8$.
Each $a\in A$ has all its neighbours in $X$, and the remaining
vertices of $N(X)$ are the vertices $q$ at distance three from $w$.
It follows that
\[
 8\leq 4s-\sum_{a\in A}(\deg(a)-1)-\sum_q(r_q-1),
\]
or $\sum_q(r_q-1)\leq3s-3m-1$. Thus
\[
 \bigl|\{q:k_q=r_q\}\bigr|
 \geq\sum_q\bigl(k_q-(r_q-1)\bigr)
 \geq(3s-9)-(3s-3m-1)=3m-8.
\]
Distinct choices of $q$ give distinct cube boundaries, as desired.
\end{proof}

\begin{lemma}\label{cube}
If equality holds in~\eqref{edge} and $P$ has no missing facet,
then $P$ is a cube.
\end{lemma}

\begin{proof}
For $d=4$ it follows from Lemma~\ref{four} that every vertex of $P$
has degree four, so all the vertex figures of $P$ are simplices.
For $d\geq5$ we now know that they are stacked simplicial polytopes.

Let $k$ be the smallest integer for which some vertex figure $L_v$
has a clique of $k$ vertices which does not span a proper face.
If all the vertex figures are simplices, then of course $k=d$.
Otherwise $k=d-1$, as is easily seen by considering the last
stacking in a stacked simplicial $(d-1)$-polytope
(see also~\cite[Lemma~8.3]{Ka}). The $d-1$ vertices of the facet
on which we stack still form a clique, but no longer span a face.
On the other hand, no face on at most $d-2$ vertices is lost in
a stacking, and any new clique of this size spans a face.

In either case $k\geq4$. We will show that the $k$ edges at $v$
corresponding to our clique can be completed to the boundary of
a $k$-cube.

Number the edges $1,\ldots,k$. By the choice of $k$, for every
proper subset $I$ of $[k]=\{1,\ldots,k\}$ the edges indexed by
$I$ span a face $F_I$ of $P$. Write $v_I$ for the vertex of $F_I$
opposite $v$, with $v_\varnothing=v$. The $v_I$ are all distinct,
since a face of a cubical polytope is determined by a pair of
opposite vertices. We have thus found the $k$ facets of our cube containing $v$
and all its vertices except the one opposite $v$. For convenience we
will omit braces in subscripts, writing, for instance, $v_{ij}$
for $v_{\{i,j\}}$.

Consider the other end $v_i$ of the $i$th edge. The $k-1$ edges
from $v_i$ to $v_{ij}$, $j\ne i$, give a clique in $L_{v_i}$.
To see this, note that the edges from $v_i$ to $v_{ij}$ and
$v_{i\ell}$ lie in a square of the $3$-cube $F_{ij\ell}$.
(It is here that we use $k\geq4$.) By the minimality of $k$ these
edges span a $(k-1)$-cube $D_i$.

For $i\in I\subsetneq[k]$, the facet of $F_I$ opposite
$F_{I\setminus\{i\}}$ has at $v_i$ just the edges from $v_i$ to
$v_{ij}$, $j\in I\setminus\{i\}$. It is therefore a face of $D_i$,
since a face of $P$ is determined by its edges at any of its
vertices. Thus $D_i$ contains all the $v_I$ with
$i\in I\subsetneq[k]$ and one further vertex $x_i$, opposite $v_i$.

We now have $k$ candidates for the vertex opposite $v$. To see that
they all agree, fix $i\ne j$ and let $D_{ij}$ be the facet of $D_i$
containing $v_{ij}$ but not $v_i$. The edges of $D_{ij}$ at $v_{ij}$
are just the $k-2$ edges joining $v_{ij}$ to $v_{ij\ell}$,
$\ell\notin\{i,j\}$. Since these edges determine $D_{ij}$, it follows
by symmetry that $D_{ij}=D_{ji}$. But $x_i$ and $x_j$ are then both
opposite $v_{ij}$ in this facet, and hence $x_i=x_j$.

Denote this common vertex by $v_{[k]}$. By construction, $v_{[k]}$
is distinct from $v_I$ for every nonempty proper subset $I$ of $[k]$
(take any $i\in I$ and consider $D_i$). Also $v_{[k]}\ne v$, since
otherwise the edge $vv_i$ would join opposite vertices of $D_i$. Thus
\[
 V(F_{[k]\setminus\{i\}})=\{v_I:i\notin I\},\qquad
 V(D_i)=\{v_I:i\in I\}.
\]
These are the vertex sets of the $2k$ facets of a $k$-cube.
Since any two of these faces of $P$ meet in a common face or not
at all, we have the required cube boundary.

If $k=d-1$, this would be a missing facet of $P$, since our
original clique does not span a face of $L_v$. Hence $k=d$.

Each ridge of
the resulting $d$-cube already belongs to two of its facets, and
since any two facets of $P$ can be joined by a sequence of adjacent
facets, these are all the facets of $P$.
\end{proof}

So far we have used only the combinatorial structure of a missing
facet. We next show that we can actually cut $P$ along it. As in
the introduction, write
\[
 \gc_2(P)=2f_1(P)-(d+1)f_0(P)+2^d.
\]

\begin{lemma}\label{cut}
Let $\Gamma$ be a missing facet of a cubical $d$-polytope $P$,
$d\geq4$. Then $\Gamma$ is the boundary of a $(d-1)$-cube $Q$
whose affine hull cuts $P$ into two smaller cubical polytopes
$P_+$ and $P_-$ with common facet $Q$. Moreover,
\[
 \gc_2(P)=\gc_2(P_+)+\gc_2(P_-).
\]
\end{lemma}

\begin{proof}
Take a hyperplane $H$ through a vertex $v$ of $\Gamma$ and its
$d-1$ neighbours in $\Gamma$. We will show that $\Gamma$ is the
boundary of the section $P\cap H$.

Here $d\geq4$, so all the squares of the $(d-1)$-cube belong to
$\Gamma$. A vertex at distance at least two from $v$ in $\Gamma$
lies in a square whose other three vertices are closer to $v$.
Since three vertices of a square determine its plane, it follows
by induction on the distance from $v$ that all the vertices of
$\Gamma$ lie in $H$.

Put $Q=P\cap H$. Each $(d-2)$-face of $\Gamma$, being a face of $P$,
is a proper face of $Q$. Thus $\dim Q=d-1$ and these faces are
facets of $Q$. They are all the facets of $Q$, by the same argument
as at the end of the preceding proof. Hence $\partial Q=\Gamma$.

Since $Q$ is not a facet of $P$, $H$ meets the interior of $P$.
On the other hand, $H\cap\partial P=\partial Q$ lies in the
$(d-2)$-skeleton of $P$, so that no facet of $P$ is cut in two.
Thus the facets of the two pieces are $Q$ and the old facets of $P$
on either side of $H$. In particular, the cut will introduce no new
faces of dimension at most $d-2$.

Finally, the additivity of $\gc_2$ follows from the observation
that in adding the face numbers of the two pieces we count the
$2^{d-1}$ vertices and $(d-1)2^{d-2}$ edges of $Q$ twice.
\end{proof}

\begin{proof}[Completion of the proof of Theorem~\ref{main}]
Suppose that $P$ is not a cube and that $\gc_2(P)=0$. Then $P$
has a missing facet by Lemma~\ref{cube}. By Lemma~\ref{cut} and
the nonnegativity of $\gc_2$, both pieces obtained by cutting $P$
along any missing facet again satisfy equality.

We would like to cut off just one cube. Of all the pieces resulting
from cutting $P$ along a missing facet, let $P_+$ be one with the
fewest vertices and let $P_-$ be the other piece. We claim that
$P_+$ is a cube.

Otherwise, by Lemma~\ref{cube}, $P_+$ itself has a missing facet,
say $\partial R$. This is also a missing facet of $P$, since all
the proper faces of $R$ are faces of $P$, and if $R$ were a facet
of $P$ it would be a facet of $P_+$ as well. Applying
Lemma~\ref{cut} to $P$, we get
\[
 P\cap\operatorname{aff}R=R\subset P_+.
\]
Thus $\operatorname{aff}R$ cuts $P_+$ in two but does not meet
the interior of $P_-$. The piece on the side opposite $P_-$ is
therefore also a piece of $P$ and has fewer vertices than $P_+$,
which contradicts our choice of $P_+$.

By induction on the number of vertices, $P_-$ is stacked cubical,
and $P$ is obtained by stacking the cube $P_+$ on the common facet.
\end{proof}

\begin{cor}\label{refeq}
For $d\geq4$, equality in~\eqref{strong} holds if and only if $P$
is stacked cubical.
\end{cor}

\begin{proof}
A cube has the same number of vertices in both colour classes,
and a stacking adds $2^{d-2}$ vertices of each colour. Thus, by
Theorem~\ref{main}, it is sufficient to show that equality in
\eqref{strong} implies $\Delta(P)=0$. For even $d$ this follows
from the result of Blind and Blind~\cite[Corollary~1]{BB}
mentioned in Section~3.

Let us therefore suppose that $d$ is odd. Choosing the colours so
that $|B|\geq|W|$, we see from the proof of
Corollary~\ref{refinement} that equality in~\eqref{strong} implies
equality throughout~\eqref{count}. We are no longer free to
interchange the colours, but we do know from Lemma~\ref{figure}
and Kalai's theorem~\cite[Theorem~7.1]{Ka} that $L_w$ is stacked
simplicial for every $w\in W$.

To see that this suffices, let
\[
 h(L,t)=\sum_{j=0}^{d-1}h_j(L)t^j
       =\sum_{i=0}^{d-1}f_{i-1}(L)t^i(1-t)^{d-1-i}
\]
be the \emph{$h$-polynomial} of a simplicial $(d-1)$-polytope $L$.
For $w\in W$ the $h$-vector of $L_w$ is $(1,r,\ldots,r,1)$, where
$r=\deg(w)-d+1$. (Each stacking increases the interior entries
of the $h$-vector by one.)

Since $d$ is odd, $h(L_w,-1)=2-r=d+1-\deg(w)$. Summing over
the white vertices and using equality in~\eqref{count}, we obtain
\[
 \sum_{w\in W}h(L_w,-1)=(d+1)|W|-f_1(P)=2^{d-1}-d\Delta(P).
\]

On the other hand, each $i$-face of $P$, $1\leq i<d$, contains
$2^{i-1}$ white vertices. Thus, by the definition of $h(L,t)$ and
Euler's formula,
\[
 \begin{aligned}
 \sum_{w\in W}h(L_w,-1)
 &=2^{d-1}|W|+2^{d-2}\sum_{i=1}^{d-1}(-1)^if_i(P)\\
 &=2^{d-2}\bigl(2|W|+2-f_0(P)\bigr)\\
 &=2^{d-2}(2-\Delta(P)).
 \end{aligned}
\]
Comparing the two expressions gives $(2^{d-2}-d)\Delta(P)=0$,
and hence $\Delta(P)=0$ since $d\geq5$.
\end{proof}

\section{The lower bound theorem and its consequences}\label{conseq}

We are now in a position to prove Jockusch's conjecture in full.
The passage from edges to faces of higher dimension is a cubical
analogue of a reduction due (independently) to McMullen, Perles and
Walkup (see~\cite[\S5]{Ka} and also~\cite[\S7.2]{AKN}).

\begin{theorem}[Cubical lower bound theorem]\label{faces}
Let $P$ be a cubical $d$-polytope with $n$ vertices, $d\geq3$.
Then
\begin{equation}\label{higher}
 2^i f_i(P)\geq
 \left[\binom di+\binom{d-1}{i-1}\right]n
 -2^d\binom{d-1}{i-1}\qquad (1\leq i\leq d-2)
\end{equation}
and
\begin{equation}\label{top}
 2^{d-1}f_{d-1}(P)\geq 2(d-1)n-2^d(d-2).
\end{equation}
For $d\geq4$, equality in any one of these inequalities holds if
and only if $P$ is stacked cubical.
\end{theorem}

In fact, for $d\geq4$ one can replace $2^d$ by $2^d-(d-1)\Delta(P)$
in the above theorem, which improves the bounds when the two colour
classes have different sizes.

\begin{proof}
For $d=3$ both inequalities are equalities, since $f_1=2n-4$ and
$f_2=n-2$. Suppose then that $d\geq4$.

Let $v$ be a vertex of $P$. Starting with a $(d-1)$-simplex, it takes
$\deg(v)-d$ stackings to obtain a stacked simplicial polytope with as
many vertices as the vertex figure $L_v$. Thus Barnette's lower
bounds~\cite{Ba71,Ba} for $L_v$ read
\[
 \begin{aligned}
 f_{i-1}(L_v)&\geq\binom di+\binom{d-1}{i-1}\bigl(\deg(v)-d\bigr)
 &&(1\leq i\leq d-2),\\
 f_{d-2}(L_v)&\geq d+(d-2)\bigl(\deg(v)-d\bigr).
 \end{aligned}
\]
(Each stacking replaces one facet by $d-1$ new ones.)

Summing over the vertices of $P$, we get $2^if_i(P)$ and
$2^{d-1}f_{d-1}(P)$ on the left by~\eqref{incidence}. On the right
we use Theorem~\ref{main} in the form
\[
 \sum_v\bigl(\deg(v)-d\bigr)=2f_1(P)-dn\geq n-2^d.
\]
This proves~\eqref{higher} and~\eqref{top}. Using~\eqref{strong}
instead gives $n-2^d+(d-1)\Delta(P)$ in place of $n-2^d$.

Notice that if the inequality for edges is strict, then so are all
the others. Thus, by Theorem~\ref{main} and Corollary~\ref{refeq},
equality in any one of the bounds implies that $P$ is stacked cubical.

Conversely, suppose that $P$ is stacked cubical. The vertex figures
of the initial cube are simplices, as are those at the new vertices
introduced at each stacking. Thus, stacking a cube on a facet $F$
stacks a simplex on $L_v$ for each $v\in F$ and leaves the other
vertex figures unchanged. Therefore every $L_v$ is stacked simplicial.
Since equality holds both in Barnette's lower bounds for the vertex
figures and in the bounds for edges, we have equality throughout.
\end{proof}

The inequalities of Theorem~\ref{faces} hold more generally for
cubical homology manifolds. There is a small difficulty here in
applying the argument of Section~3, since the graph of a cubical
manifold is not necessarily bipartite.

\begin{theorem}\label{manifold}
Let $X$ be a connected cubical homology $(d-1)$-manifold without
boundary over a field, $d\geq4$. Then~\eqref{higher} and~\eqref{top}
hold for $X$, with $n=f_0(X)$. If the graph of $X$ is bipartite,
$2^d$ can be replaced in both inequalities by $2^d-(d-1)\Delta(X)$.
If it is not bipartite, $2^d$ can be replaced by $2^{d-1}$.
\end{theorem}

\begin{proof}
Suppose first that the graph of $X$ is bipartite, with colour classes
$B$ and $W$. As before, let $\Delta(X)=\dd$.

In place of the vertex figure at $v$ we now work with the link $L_v$
of $v$ in $X$, a simplicial homology $(d-2)$-sphere. By
Kalai~\cite[Theorems~6.1 and~6.2]{Ka} its graph is generically
rigid in $\R^{d-1}$ and its face numbers satisfy Barnette's lower
bounds. (For the rigidity assertion see also Fogelsanger~\cite{Fog}
and~\cite[Theorem~3.14]{CJT}.)

In the proof of Lemma~\ref{local} we can therefore choose the $q_b$
in~\eqref{spec} generically in $\R^{d-1}$. The resulting framework
is infinitesimally rigid and the vertices of $T$ are affinely
independent. Again, the $z_{ab}$ are distinct, since two squares
of $X$ cannot have the same pair of opposite vertices.

This proves Lemma~\ref{local} for $X$. Any two facets of $X$ can be
joined by a sequence of adjacent facets, so the rest of the proof
of~\eqref{strong} applies unchanged. The remaining inequalities
follow as in the proof of Theorem~\ref{faces}.

Now suppose that the graph of $X$ is not bipartite. This case can be
reduced to the previous one by passing to a suitable double cover of
$X$. To construct this cover, take two copies of each cube of $X$,
one for each of the two proper colourings of its vertices in black
and white. Glue the copies along common faces whenever their
colourings agree there.

Let $\widetilde X$ be the resulting complex. Its graph is bipartite,
and any two cubes of $\widetilde X$ are either disjoint or meet in
a common face. Each vertex $v$ of $X$ has two lifts, one black and
one white, both with links naturally isomorphic to that of $v$.

If the graph of $X$ were bipartite, then $\widetilde X$ would consist
simply of two disjoint copies of $X$. In our case, however, the graph
contains an odd cycle, which lifts to a path joining the two copies of
its initial vertex. Since $X$ is connected, so is $\widetilde X$.

Each face of $X$ has two lifts, so $f_i(\widetilde X)=2f_i(X)$ for
$0\leq i<d$. Applying~\eqref{higher} and~\eqref{top} to $\widetilde X$
and dividing by two, we see the required inequalities.
\end{proof}

As a further application of Proposition~\ref{restrict}, we can answer
a question of Kalai, Nevo and Novik~\cite[Problem~6.1]{KNN} concerning
$(1,d)$-rigidity. The problem is whether the graph of every cubical
$d$-polytope (even $d$) can be made $(1,d)$-rigid by adding
$2^{d-1}-d$ edges, as was shown to be true
in~\cite[Proposition~6.7]{KNN} for the stacked cubical polytopes.

\begin{cor}\label{completion}
Let $F$ be a facet of a cubical $d$-polytope $P$, $d\geq4$.
The graph of $P$ can be made $(1,d)$-rigid by adding $2^{d-1}-d$
edges within $F$.
\end{cor}

\begin{proof}
In view of Proposition~\ref{restrict}, it is sufficient to make the
graph of $F$ itself $(1,d)$-rigid.

Let $m=2^{d-2}$ be the number of vertices of each colour in $F$.
Fix a black vertex $b_0$ in $F$ and join it to the $m-d+1$ white
vertices of $F$ not already adjacent to it. Give each of the
remaining $m-1$ black vertices a $d$th white neighbour in $F$.
(This is possible since $m\geq d$ and the graph of $F$ is
$(d-1)$-regular.) Thus the total number of edges added is
$(m-d+1)+(m-1)=2^{d-1}-d$.

Let $(u,s)$ be a motion of the resulting graph, where $p$ is generic.
Since $b_0$ is adjacent to every white vertex $w$, we have
$s_w=-p_w\cdot u_{b_0}$ for all $w$. Thus for any other black
vertex $b$, the vector $u_b-u_{b_0}$ is orthogonal to the $d$ vectors
$p_w$ that correspond to its neighbours. These vectors form a basis
of $\R^d$, so $u_b=u_{b_0}$ and the motion is trivial.
\end{proof}

For a stacked cubical polytope all $2^{d-1}-d$ edges are needed,
regardless of where they are added.
In this case equality holds throughout~\eqref{count}, so that
the space of motions has dimension $2^{d-1}$. The trivial motions
form a subspace of dimension $d$, and each new edge reduces the
dimension by at most one.

We conclude this paper by returning to the Cubical Generalised Lower Bound Conjecture. The conjecture is true for all $d\leq5$~\cite{AKN}. Using our Theorem~\ref{main}, we can now verify it for $d=7$ as well.

\begin{cor}\label{cone}
The closed convex cone generated by the cubical $g$-vectors of $7$-polytopes is the nonnegative orthant in $\R^3$.
\end{cor}

\begin{proof}
Adin, Kalmanovich and Nevo~\cite{AKN} proved that the cone in question contains the nonnegative orthant. For the reverse inclusion we already have $\gc_1\geq0$ by Blind and Blind~\cite{BB90} and $\gc_2\geq0$ by our Theorem~\ref{main}. The final inequality $\gc_3\geq0$ is due to Klee~\cite[Proposition~3.7]{K}, whose short argument we will include here.

Let $P$ be a cubical $d$-polytope. By Hetyei's formula~\cite[Theorem~9]{A}, Adin's long cubical $h$-numbers satisfy
\[
\hc_0(P)=2^{d-1},\qquad
\hc_j(P)+\hc_{j+1}(P)
=\sum_v h_j(L_v)\qquad(0\leq j<d).
\]
When we subtract consecutive equations, we get
\begin{equation}\label{linkg}
\sum_v g_j(L_v)=\hc_{j+1}(P)-\hc_{j-1}(P)
=\gc_j(P)+\gc_{j+1}(P)
\qquad(1\leq j<d),
\end{equation}
where $g_j=h_j-h_{j-1}$ and $\gc_j=\hc_j-\hc_{j-1}$.

For $d=7$, it follows from the cubical Dehn--Sommerville relations~\cite[Theorem~5(ii)]{A} that $\hc_4=\hc_3$. Thus, with $j=3$ in~\eqref{linkg},
\[
\gc_3(P)=\sum_v g_3(L_v)\geq0
\]
by the simplicial $g$-theorem~\cite{S}.
\end{proof}

It is perhaps curious that the above argument works for $d=7$ but not for $d=6$. In that case we have $\hc_4=\hc_2$, and~\eqref{linkg} with $j=3$ brings us only to $0=0$.

Of the three facets of the cone in Corollary~\ref{cone}, only the facet $\gc_3=0$ contains a cubical $g$-vector in its relative interior. For example, the $2$-elementary cubical $7$-polytope of Blind and Blind~\cite{BB95} has the $g$-vector $(96,32,0)$ (see~\cite[\S7.1]{AKN}).

To see what happens on the other two facets, let $P$ be a cubical $7$-polytope. If $\gc_1(P)=0$, then $P$ has $128$ vertices and is a cube~\cite{BB90}. Thus $\gc(P)=0$.

Suppose now that $\gc_2(P)=0$. By Theorem~\ref{main}, $P$ is stacked cubical and hence all its vertex figures are stacked simplicial, as we saw in the proof of Theorem~\ref{faces}. Thus $g_2(L_v)=0$ for every vertex $v$ of $P$, and it follows from~\eqref{linkg} that $\gc_3(P)=0$ as well.

A $7$-cube has $128$ vertices, and $64$ are added in each stacking, so after $t$ stackings $\gc_1(P)=f_0(P)-128=64t$. Since $t$ can be any nonnegative integer, the set of cubical $g$-vectors on this facet is
\[
\{(64t,0,0):t\in\mathbb Z_{\geq0}\}.
\]

\noindent\emph{Acknowledgements.}
I thank Gil Kalai for his warm encouragement and support. In addition, I thank
Eran Nevo and Isabella Novik for helpful comments on an earlier
version of this paper.

\medskip
The proofs of the lower bounds in Theorems~\ref{main} and~\ref{faces}
have been formally verified in Lean~4~\cite{Lean}. The formalisation
also shows that stacked cubical polytopes attain these bounds.
It includes Proposition~\ref{restrict}, Corollary~\ref{refinement}
and the edge bound in Theorem~\ref{manifold} when the graph is bipartite.

\medskip
This work was developed in collaboration with AI tools. The author
became interested in the Cubical Lower Bound Conjecture while studying
applications of rigidity theory to polytopes, in particular in connection
with a conjecture of Pak~\cite{Pak} on the minimum number of vertices of
a simple $4$-polytope with no triangular or quadrilateral faces. The core
idea of propagating rigidity from a single facet was developed in the
course of an investigation on Pak's conjecture (as part of an argument
that used local rigidity to propagate geometric information from a
tetrahedral facet across the polytope).

GPT-5.6 Sol, GPT-6 Astra and Moonshot Kimi K3 were used to assist in
developing and refining the proofs and in searching the literature.
The Lean~4 formalisation described above was completed
by GPT-6 Astra and checked independently by the author.

\end{document}